\RequirePackage[OT1]{fontenc}
\documentclass[letterpaper,10pt,conference]{ieeeconf}
\IEEEoverridecommandlockouts
\usepackage{amsmath,amssymb,graphicx,booktabs}
\usepackage{cite,balance}
\usepackage[hidelinks]{hyperref}
\newtheorem{assumption}{Assumption}
\newtheorem{lemma}{Lemma}
\newtheorem{proposition}{Proposition}
\newtheorem{theorem}{Theorem}
\newcommand{\R}{\mathbb R}
\newcommand{\col}{\operatorname{col}}
\newcommand{\rank}{\operatorname{rank}}
\newcommand{\im}{\operatorname{im}}
\newcommand{\spec}{\operatorname{spec}}
\newcommand{\diag}{\operatorname{diag}}
\newcommand{\proofend}{\hfill$\square$}
\renewenvironment{proof}{\par\noindent\emph{Proof:}\ }{\proofend\par}
\title{Optimal Output Regulation from Input-Output Data\\via Controller-State Reset}
\author{Ngoc Tuan Dinh, Alexey Peregudin, Oleg Borisov, and Andrei Zhivitskii
\thanks{\raggedright N. T. Dinh is with ITMO University, St. Petersburg, Russia.
Email: \texttt{dinhngoctuan6789@gmail.com}.}%
\thanks{\raggedright A. Peregudin is with the University of Sheffield, Sheffield,
United Kingdom. Email: \texttt{a.peregudin@sheffield.ac.uk}.}
\thanks{\raggedright O. Borisov is with ITMO University, St. Petersburg, Russia.
Email: \texttt{borisov@itmo.ru}.}
\thanks{\raggedright A. Zhivitskii is with ITMO University, St. Petersburg, Russia.
Email: \texttt{zhivitckii@itmo.ru}.}}%
\begin{document}
\maketitle
\thispagestyle{empty}
\pagestyle{empty}

\begin{abstract}
We consider optimal output regulation of an unknown continuous-time linear plant whose measured output is also the regulated output. Reproducing the full-information optimal policy requires both compatible controller gains and appropriate controller initialization. We characterize gain compatibility and construct gains from filtered input-output data, together with a joint reset of the filters and internal model. Under exact-data and rank assumptions, the resulting plant--controller interconnection is internally stable and recovers the optimal policy and cost-to-go from the reset time, for arbitrary initial filter states. The guarantee is independent of the nonunique output map returned by identification, even if its associated uncontrollable dynamics are unstable. Plant and exosystem states are unmeasured; the plant order and exogenous frequencies are known. A linearized quadruple-tank example illustrates cost improvement, the role of each reset component, and sensitivity to errors in the reset data.
\end{abstract}

\section{Introduction}
Output regulation does not guarantee an optimal transient. The full-information optimum balances output error against deviation from the generally time-varying steady-state input. Recovering it from input-output data requires compatible gains and controller initialization that preserves the persistent forced response.

The internal model principle and regulator equations underpin output regulation \cite{FrancisWonham1976,Francis1977,Huang2004}; optimal regulation supplies the full-information benchmark \cite{Krener1992,Saberi2000ACC}, also pursued through data-driven state feedback \cite{GaoJiang2016TAC}. For output-feedback LQR, Rizvi and Lin \cite{RizviLin2020TCYB} learn gains from filtered signals; the applied policy approaches the optimum as the observer transient decays. Lin, Lin and Huang \cite{LinLinHuang2025arXiv} develop the associated Riccati relation and learning equations, including semidefinite solutions. Xie et al.\ \cite{Xie2025TAC} establish exact observer-transient compensation for LQR with unknown dynamics and initial state. Regulation additionally requires coordination with persistent forcing and the internal model.

For output regulation, Xie et al.\ \cite{XieZhengLanYu2023} combine dynamic output feedback, a virtual exosystem and value iteration. Lin and Huang \cite{LinHuang2026arXivOR} use separate measured and regulated signals and a known modal basis for unmeasured exogenous signals. Their auxiliary LQR benchmark penalizes deviations of the plant augmented with the internal model, and the learning procedure allows the observer transient to decay. Here the same output is measured and regulated, and the objective \eqref{eq:cost} penalizes only that output and the input deviation.

Filtered nonminimal realizations support data-driven stabilization and regulation \cite{Bosso2026TAC}; the intrinsic dimension $n(m+1)$ and reduced output-feedback LQR regressions are established in \cite{Chen2026MIMO}. We also build on Sylvester-equation forwarding \cite{SimpsonPorcoAstolfiScarciotti2024} and regulator initialization for transient optimization \cite{Carnevale2017}. The remaining question is exact recovery despite arbitrary filter initialization and a nonunique learned output map. Coordinates excluded from gain synthesis carry both decaying transients and persistent forcing. The reset must cancel the terms that obstruct optimality, preserve the forced response, and align the internal model.

We establish two connected results. Proposition~\ref{prop:compatibility} characterizes which stabilizing gains admit an optimal initialization, provided no filter pole is an eigenvalue of $A-BK$. Theorem~\ref{thm:main} constructs compatible gains and a joint reset without this extra condition. It proves internal stability and exact recovery from the reset time, even when the identified realization has unstable uncontrollable modes. For fixed bases and tuning, every regression solution and every valid correction give the same recovered input.

We assume exact data, known plant order and frequencies, and the structural and rank conditions below. Optimality holds from the reset time on; earlier cost is not recovered. The linearized example illustrates the reset mechanism and sensitivity of the offline reset fit; a general noisy-data guarantee remains open.

\begin{samepage}
\emph{Notation.} $|a|_P^2=a^\top Pa$; $\|\cdot\|_2$ is the Euclidean vector or induced matrix norm; $\dagger$ denotes the Moore--Penrose inverse. The symbols $\col$, $\otimes$, $\im$ and $\ker$ denote stacking, Kronecker product, image and kernel. Internal stability means exponential stability for $v=0$.
\par\end{samepage}

\section{Problem and optimal-policy benchmark}\label{sec:problem}
Consider the unknown plant and exosystem
\begin{equation}\label{eq:plant}
\dot x=Ax+Bu+Ev,\quad \dot v=Sv,\quad y=Cx+Fv,
\end{equation}
where $x\in\R^n$, $u,y\in\R^m$ and $v\in\R^{n_v}$. Only $u$ and $y$ are measured. The objective is to drive this same output $y$ to zero. A reference may be incorporated in $Fv$, so $y$ can be a measured tracking error. The plant order and exogenous frequencies are known; the plant matrices, disturbance amplitudes and states are not.

\begin{assumption}\label{ass:plant}
The pair $(A,B)$ is controllable, $(C,A)$ is observable, and $S$ is semisimple with imaginary-axis eigenvalues. For every $\lambda\in\spec(S)$, the matrix
\begin{equation}\label{eq:nonresonance}
\begin{bmatrix}A-\lambda I&B\\ C&0\end{bmatrix}
\quad\text{is nonsingular.}
\end{equation}
\end{assumption}

The regulator equations uniquely determine the state map $X$ and steady-state input map $U_\star$:
\begin{equation}\label{eq:regulator}
XS=AX+BU_\star+E,\quad CX+F=0.
\end{equation}
With $\bar x=x-Xv$ and $\bar u=u-U_\star v$, the dynamics are $\dot{\bar x}=A\bar x+B\bar u$ and $y=C\bar x$. For $Q\succ0$ and $R\succ0$, define the regulation cost
\begin{equation}\label{eq:cost}
J_T(u)=\int_T^\infty\bigl(|y(t)|_Q^2+|u(t)-U_\star v(t)|_R^2\bigr)\,dt.
\end{equation}
The unmeasured steady-state input $U_\star v(t)$ is generally time-varying. It specifies the benchmark, but is not required by the algorithm. Assumption~\ref{ass:plant} gives the unique positive definite stabilizing Riccati solution
\begin{equation}\label{eq:care}
A^\top P+PA-PBR^{-1}B^\top P+C^\top QC=0.
\end{equation}
Put $K=R^{-1}B^\top P$ and $A_K=A-BK$. The optimal policy and value are
\begin{equation}\label{eq:optimal}
u_\star(x,v)=-Kx+(U_\star+KX)v,\quad J_T^\star=|\bar x(T)|_P^2.
\end{equation}
Completion of squares yields, for inputs with finite cost,
\begin{equation}\label{eq:excess}
J_T-J_T^\star=\int_T^\infty|u(t)-u_\star(x(t),v(t))|_R^2\,dt.
\end{equation}
Indeed, choose $L$ with $A-LC$ Hurwitz. The stable equation
\[
\dot{\bar x}=(A-LC)\bar x+B\bar u+Ly
\]
is driven by square-integrable signals when the cost is finite, so $\bar x(t)\to0$ and the terminal quadratic term vanishes. Exact optimality therefore means matching the optimal input along the actual plant trajectory. If recovery occurs at $T$, the excess accumulated before $T$ remains.

\noindent\emph{Problem.} From an experiment satisfying Assumption~\ref{ass:data}, the implemented filter states and a suitable observation window, compute gains and a reset at $T$ giving internal stability and $u(t)=u_\star(x(t),v(t))$ for $t>T$, for every plant/exosystem initial state and arbitrary initial controller states. The reset may change controller states and the input, while $x,v$ remain continuous. Cost~\eqref{eq:cost} has no separate reset penalty.

Let $d$ be the degree of the minimal polynomial of $S$. The known real modal basis $\phi\in\R^d$ contains the constant and harmonic modes, with $\dot\phi=S_\phi\phi$. Every exosystem trajectory is $v=\Omega\phi$ for an unknown constant matrix $\Omega$. The $m$-copy internal model is
\begin{equation}\label{eq:im}
\dot z=G_1z+G_2y,\quad G_1=I_m\otimes\Phi,\quad G_2=I_m\otimes g,
\end{equation}
where $(\Phi,g)$ is a controllable realization with this characteristic polynomial. Its dimension is $n_z=md$.

\subsection{Compatible gains and initialization}
First consider full information to separate gain design from initialization. Define
\begin{equation}\label{eq:physicalW}
WA_K-G_1W=G_2C,\quad H=-WB.
\end{equation}
The spectra are disjoint because $A_K$ is Hurwitz and $G_1$ has imaginary-axis eigenvalues. Condition~\eqref{eq:nonresonance} implies that $(G_1,H)$ is controllable: a left uncontrollable eigenvector, together with \eqref{eq:physicalW}, would give a nonzero left null vector of the matrix in \eqref{eq:nonresonance}. Choose $K_z$ so that $F_z=G_1+HK_z$ is Hurwitz, and let
\begin{equation}\label{eq:sfdesign}
u=-(K+K_zW)x+K_zz.
\end{equation}
The same stable/imaginary-axis separation gives a unique solution $\Sigma$ of
\begin{equation}\label{eq:sigma}
\Sigma S=F_z\Sigma+G_2F-WE.
\end{equation}
Define $\chi=z-Wx-\Sigma v$. For $v=0$, the coordinates $(x,z-Wx)$ form a stable cascade with diagonal blocks $A_K,F_z$. The resulting stable loop has a unique exogenous steady response; its internal model forces $y=0$, and \eqref{eq:regulator} fixes its input as $U_\star v$. Thus $K_z\Sigma=U_\star+KX$ and
\begin{equation}\label{eq:mismatch}
\dot\chi=F_z\chi,\quad u-u_\star=K_z\chi.
\end{equation}
Compatible gains therefore give stable mismatch dynamics; setting $z(T^+)=Wx(T)+\Sigma v(T)$ sets the mismatch to zero. The next sections perform both tasks using measured data alone.

\section{Gain compatibility and learned coordinates}\label{sec:data}
\subsection{Filter architecture and gain compatibility}
Choose distinct real poles $\lambda_i<0$, $i=1,\ldots,n$, and a controllable companion pair $(A_f,b_f)$ with these poles. Run the known filters
\begin{equation}\label{eq:filters}
\dot\zeta=A_{\zeta}\zeta+B_uu+B_yy,\quad A_{\zeta}=I_{2m}\otimes A_f,
\end{equation}
where $B_u=\col(I_m\otimes b_f,0)$, $B_y=\col(0,I_m\otimes b_f)$ and $n_\zeta=2nm$. These controller states are available without measuring $x$. Any known similarity of the filters is equally valid. Write $e^{A_{\zeta}t}=\sum_iV_i e^{\lambda_it}$, where $V_i$ are the spectral projectors. Subscripts $f,z,r,h$ refer to the filter, internal model, reachable and complementary coordinates, respectively.

\begin{proposition}[Compatibility]\label{prop:compatibility}
Let Assumption~\ref{ass:plant} hold, with no filter pole in $\spec(A_K)$. Define $Y$ by
\begin{equation}\label{eq:Y}
YA_K=A_{\zeta}Y+B_yC-B_uK.
\end{equation}
For any gains $K_o,K_z$ giving an internally stable controller $u=-K_o\zeta+K_zz$ with \eqref{eq:im} and \eqref{eq:filters}, an initialization attaining $J_0^\star$ for every $(x(0),v(0))$ exists if and only if
\begin{equation}\label{eq:compatibility}
K_oY-K_zW=K.
\end{equation}
\end{proposition}
\vspace{4pt}%
\begin{proof}
For $v=0$, optimality requires $x=e^{A_Kt}x(0)$ and $u=-Kx$. Equations~\eqref{eq:physicalW} and \eqref{eq:Y} then give
\[
\zeta=Yx+e^{A_{\zeta}t}a,\quad z=Wx+e^{G_1t}b.
\]
The input identity separates into the disjoint spectra of $A_K,A_{\zeta},G_1$. Its $A_K$ component must vanish for every $x(0)$, yielding \eqref{eq:compatibility}.

Conversely, internal stability and the internal model give steady maps $(X,Z_\zeta,Z_z)$ with input $U_\star v$. Initialize
\[
\zeta_0=Y\bar x_0+Z_\zeta v_0,\quad z_0=W\bar x_0+Z_zv_0.
\]
The Sylvester and steady-state equations preserve these relations along the optimal trajectory. Equation~\eqref{eq:compatibility} makes the applied input equal to \eqref{eq:optimal}.
\end{proof}
This structural test uses the plant model. The construction below neither evaluates $Y$ nor requires the additional separation from $\spec(A_K)$.

\subsection{Identifying the output map}
For analysis, observability provides an injection $L$ and a full-row-rank map $M$ satisfying
\begin{equation}\label{eq:observermaps}
MA_{\zeta}=(A-LC)M,\quad MB_u=B,\quad MB_y=L,
\end{equation}
with $\spec(A-LC)=\{\lambda_i\}$. Expanding the observer resolvent in the companion-filter basis \cite{Kreisselmeier1977} gives the observer/filter parameterization
\begin{equation}\label{eq:observer}
x=M\zeta+\Pi v+\varepsilon,\quad \dot\varepsilon=(A-LC)\varepsilon,
\end{equation}
where $\Pi S=(A-LC)\Pi+E-LF$ separates the exogenous contribution from the decaying error $\varepsilon$. These maps are used only in the analysis. Set $A_\rho=A_{\zeta}+B_yCM$, and denote the reachable subspace of $(A_\rho,B_u)$ by $\mathcal C$.

Call $\Theta$ a \emph{consistent output map} if, for every input and every plant, exosystem and filter initial state, $y-\Theta\zeta$ is a combination of the filter modes and the modes of $\phi$. The observer choice $\Theta=CM$ is consistent, but need not be the one learned.

\begin{lemma}\label{lem:common}
The subspace $\mathcal C$ has dimension $n_r=n(m+1)$ and $M\mathcal C=\R^n$. An output map is consistent exactly when the rows of $\Theta-CM$ annihilate $\mathcal C$. Every $A_\Theta=A_{\zeta}+B_y\Theta$ agrees with $A_\rho$ on $\mathcal C$. The residual $y-\Theta\zeta$ and each $w\zeta$, where $w$ annihilates $\mathcal C$, are input-independent combinations of filter and exosystem modes.
\end{lemma}
\begin{proof}
Let $G(s)=C(sI-A)^{-1}B$ and $\Lambda(s)=\prod_i(s-\lambda_i)$. A row $w$ of filter coordinates corresponds to polynomial rows $a(s),b(s)$ of degree below $n$, with transfer $(a+bG)/\Lambda$ from $u$ to $w\zeta$. Thus $w\mathcal C=0$ exactly when $a=-bG$. Writing $b(s)=\sum_{k=0}^{n-1}b_ks^k$, polynomial division gives
\[
b(s)G(s)=p_b(s)+q_b(sI-A)^{-1}B,
\]
where $p_b$ is polynomial and $q_b=\sum_{k=0}^{n-1}b_kCA^k$. Controllability makes the strictly proper remainder vanish exactly when $q_b=0$. By observability, the map from the $nm$ coefficients of $b$ to $q_b$ has rank $n$. Its nullity is therefore $nm-n$; each such $b$ fixes $a$ uniquely. Hence $\dim\mathcal C=2nm-(nm-n)=n(m+1)$.

For these annihilating rows, the input terms and plant poles cancel; the remaining response has only the simple poles of $\Lambda$ and $S$, giving the stated modal form. Applied to $y-\Theta\zeta$, the same transfer argument gives consistency precisely when $\Theta-CM$ annihilates $\mathcal C$. Finally, $MA_\rho=AM$ and $MB_u=B$ imply $M\mathcal C=\R^n$ by controllability.
\end{proof}

Thus $(A_\Theta,B_u,\Theta)$ is a nonminimal realization of the plant's input-output dynamics. Initial conditions and forcing still contribute the residual in Lemma~\ref{lem:common}. Run the continuous-time filters during the experiment and record $N$ samples of their states. With a fixed time origin, set $\tau(t)=\col(e^{\lambda_1t},\ldots,e^{\lambda_nt},\phi(t))$ and form the data matrix
\begin{equation}\label{eq:data}
\mathcal D=\begin{bmatrix}
\zeta(t_1)&\cdots&\zeta(t_N)\\
\tau(t_1)&\cdots&\tau(t_N)
\end{bmatrix}^{\!\top}.
\end{equation}
\begin{assumption}\label{ass:data}
The data matrix $\mathcal D$ has rank $n_r+n+d$.
\end{assumption}
Of the $n_\zeta=2nm$ filter coordinates, $n_r=n(m+1)$ are reachable and $n_h=n(m-1)$ are complementary. Lemma~\ref{lem:common} supplies $n_h$ structural null vectors for the $n_\zeta+n+d$ columns of $\mathcal D$; Assumption~\ref{ass:data} rules out additional rank loss. Every exact regression solution $y=\Theta\zeta+L_\tau\tau$ is then consistent, although $\Theta$ is nonunique for $m>1$. The filter blocks of the right null vectors span $\mathcal C^\perp$. Obtain orthonormal bases $U_h$ for this span and $U_c$ for its complement. Null vectors are expressed in the original filter coordinates.

The Kalman controllability decomposition $\zeta=U_c\xi+U_hh$ gives reachable coordinates $\xi$ and complementary coordinates $h$:
\begin{equation}\label{eq:blocks}
\begin{bmatrix}U_c^\top\\U_h^\top\end{bmatrix}A_\Theta[U_c\ U_h]
=\begin{bmatrix}A_r&A_{rh}\\0&A_h\end{bmatrix},
\end{equation}
where $B_r=U_c^\top B_u$, $B_{yr}=U_c^\top B_y$, $C_r=\Theta U_c$, $C_h=\Theta U_h$. The reachable realization $(A_r,B_r,C_r)$ is independent of $\Theta$, controllable and detectable. Its extra $nm$ modes are stable, unobservable filter modes: with $M_c=MU_c$,
\begin{equation}\label{eq:intertwine}
M_cA_r=AM_c,\quad M_cB_r=B,\quad C_r=CM_c,
\end{equation}
and $A_\rho=A_{\zeta}$ on $\mathcal C\cap\ker M$. The uncontrollable block $A_h$ of the identified realization may be unstable. The implemented filters retain the stable matrix $A_\zeta$; their residual and complementary signals follow Lemma~\ref{lem:common}, not arbitrary free trajectories of $A_h$. These signals, including their persistent forcing, still matter to the reset.

\section{Exact recovery from input-output data}\label{sec:reset}
We now construct $K_o,K_z$. The unobservable filter directions do not contribute to the cost. Consequently, the reduced value matrix is semidefinite: $P_r=M_c^\top PM_c\succeq0$, with rank $n$ and kernel dimension $nm$. Compute it and the forwarding map from
\begin{equation}\label{eq:reducedcare}
A_r^\top P_r+P_rA_r-P_rB_rR^{-1}B_r^\top P_r+C_r^\top QC_r=0,
\end{equation}
\begin{equation}\label{eq:reducedW}
W_r(A_r-B_rK_r)-G_1W_r=G_2C_r,
\end{equation}
where $K_r=R^{-1}B_r^\top P_r$. Set $H=-W_rB_r$ and choose $K_z$ so that $F_z=G_1+HK_z$ is Hurwitz. One explicit choice uses $G_\alpha=G_1+\alpha I$, $\alpha>0$, and $Z_\alpha\succ0$ solving
\begin{equation}\label{eq:tuning}
G_\alpha Z_\alpha+Z_\alpha G_\alpha^\top=HR^{-1}H^\top.
\end{equation}
Then $K_z=-R^{-1}H^\top Z_\alpha^{-1}$ gives $F_z$ the poles of $G_1-2\alpha I$. This follows from
$Z_\alpha^{-1}F_zZ_\alpha=-G_1^\top-2\alpha I$; controllability makes $Z_\alpha\succ0$. Implement
\begin{equation}\label{eq:controller}
u=-K_o\zeta+K_zz,\quad K_o=(K_r+K_zW_r)U_c^\top,
\end{equation}
together with \eqref{eq:im} and \eqref{eq:filters}. Gain synthesis uses $n_r$ coordinates; all $n_\zeta$ filter states are retained for the reset.

The reset has three operations: separate decaying and persistent modes in both residual signals; correct the filter state while preserving the persistent response; and align the internal-model state with the optimal policy. Use local time $t=0$ at the start of a window ending at $T$.
\begin{assumption}[Reset window]\label{ass:window}
The sampled matrix with rows $\tau(t_k)^\top$ on the reset window has column rank $n+d$.
\end{assumption}
Assumption~\ref{ass:data} implies this condition for the identification record; a new window requires a separate check. Using one time origin for exponentials and harmonics, fit
\begin{equation}\label{eq:residuals}
\begin{aligned}
y-\Theta\zeta&=\sum_i c_i^y e^{\lambda_it}+R_y\phi(t),\\
h=U_h^\top\zeta&=\sum_i c_i^h e^{\lambda_it}+R_h\phi(t).
\end{aligned}
\end{equation}
Solve for an initial-filter correction $\delta\in\R^{n_\zeta}$:
\begin{equation}\label{eq:joint}
\Theta V_i\delta=c_i^y,\quad U_h^\top V_i\delta=-c_i^h,
\quad i=1,\ldots,n.
\end{equation}
Here $R_y\in\R^{m\times d}$ and $R_h\in\R^{n_h\times d}$. The superscript $c$ denotes the corrected state $\zeta^c(t)=\zeta(t)+e^{A_{\zeta}t}\delta$. This cancels the decaying terms in both residuals, while preserving $U_h^\top\zeta^c=R_h\phi$. The latter must not be set to zero: it contributes to the reduced forcing through
\begin{equation}\label{eq:forcing}
E_r=A_{rh}R_h+B_{yr}R_y,\quad F_r=C_hR_h+R_y.
\end{equation}
Here $E_r\in\R^{n_r\times d}$ and $F_r\in\R^{m\times d}$. The corrected reduced state $\xi^c=U_c^\top\zeta^c$ obeys
\begin{equation}\label{eq:corrected}
\dot\xi^c=A_r\xi^c+B_ru+E_r\phi,\quad y=C_r\xi^c+F_r\phi.
\end{equation}
Compute the unique solution $\Psi\in\R^{n_z\times d}$ of
\begin{equation}\label{eq:Psi}
\Psi S_\phi=F_z\Psi+G_2F_r-W_rE_r,
\end{equation}
and simultaneously reset the two controller states:
\begin{equation}\label{eq:reset}
\zeta(T^+)=\zeta^c(T),\quad z(T^+)=W_r\xi^c(T)+\Psi\phi(T).
\end{equation}
The plant and exosystem states remain unchanged. Unknown phases are absorbed into fitted coefficients, which must be evaluated with the same local time origin used in the fit.

\begin{theorem}[Optimal recovery]\label{thm:main}
Let Assumptions~\ref{ass:plant} and \ref{ass:data} hold. For every consistent output map, the following conclusions hold.

\emph{Design and stability.} The reduced Riccati equation has a unique stabilizing solution; \eqref{eq:reducedW} and \eqref{eq:Psi} are uniquely solvable; and $(G_1,H)$ is controllable. Controller~\eqref{eq:controller} gives an internally stable plant--controller interconnection, without requiring $A_h$ to be Hurwitz.

\emph{Recovery.} Under Assumption~\ref{ass:window}, for any locally square-integrable window input and arbitrary initial controller states, \eqref{eq:joint} is solvable. Every solution used in \eqref{eq:reset} yields
\begin{equation}\label{eq:recovery}
u(t)=u_\star(x(t),v(t))\quad(t>T),\quad J_T=J_T^\star.
\end{equation}
\emph{Independence.} For fixed bases and tuning, the gains, corrected forcing and correction solution set are independent of the consistent output map. Non-uniqueness of $\delta$ has no effect on the future plant input.
\end{theorem}
\begin{proof}
\emph{Design.} By \eqref{eq:intertwine}, $P_r=M_c^\top PM_c$ solves \eqref{eq:reducedcare}, $K_r=KM_c$, and $A_r-B_rK_r$ induces $A_K$ through $M_c$, with stable filter modes on $\ker M_c$. Detectability gives the unique stabilizing solution. Likewise $W_r=WM_c$, so $-W_rB_r=-WB$ and the controllability argument of Section~\ref{sec:problem} applies. The stable spectra of $A_r-B_rK_r$ and $F_z$ are disjoint from those of $G_1$ and $S_\phi$, respectively, giving both Sylvester solutions.

\emph{Stability.} For $v=0$, put $r=y-\Theta\zeta$ and $\sigma=z-W_r\xi$. Lemma~\ref{lem:common} makes $h,r$ decaying filter modes, independently of $u$. With $A_{\rm cl}=A_r-B_rK_r$, $D_h=G_2C_h-W_rA_{rh}$ and $D_r=G_2-W_rB_{yr}$, the implemented dynamics are
\[
\begin{aligned}
\dot\xi&=A_{\rm cl}\xi+B_rK_z\sigma+A_{rh}h+B_{yr}r,\\
\dot\sigma&=F_z\sigma+D_hh+D_rr.
\end{aligned}
\]
The diagonal blocks $A_{\rm cl},F_z$ are Hurwitz, so $\xi,\sigma$, and hence $\zeta,z$, decay exponentially. Equation~\eqref{eq:observer} then gives $x\to0$ exponentially, without using $A_h$.

\emph{Reset feasibility.} Let $Z_fS=A_{\zeta}Z_f+B_uU_\star$ be the filter steady map. Equations~\eqref{eq:regulator} and \eqref{eq:observermaps} imply $MZ_f+\Pi=X$ by Sylvester uniqueness. Write $\bar\zeta=\zeta^c-Z_fv$ and $\bar x=x-Xv$. Since $M\mathcal C=\R^n$, choose $\bar\zeta(0)\in\mathcal C$ with $M\bar\zeta(0)=\bar x(0)$. The corrected observer error is zero and remains zero. Consequently $y=CM\bar\zeta$ and
\[
\dot{\bar\zeta}=A_\rho\bar\zeta+B_u(u-U_\star v),
\]
which preserves $\bar\zeta\in\mathcal C$. Consistency therefore gives
\[
U_h^\top\zeta^c=U_h^\top Z_fv,\quad
y-\Theta\zeta^c=-\Theta Z_fv.
\]
Both residuals contain only exosystem modes. Thus the difference between this corrected initial filter state and $\zeta(0)$ solves \eqref{eq:joint} for every locally square-integrable window input.

\emph{Recovery.} For any solution, $y-\Theta\zeta^c$ and $h^c$ contain only exosystem modes. As $\Theta-CM$ annihilates $\mathcal C$, the same holds for $y-CM\zeta^c$. Equation~\eqref{eq:observer}, observability and separation of stable and exogenous modes then force $\varepsilon^c=0$. The steady coefficient is $R_h=U_h^\top Z_f\Omega$. Thus, with $Z_r=U_c^\top Z_f\Omega$,
\[
x-Xv=M_c(\xi^c-Z_r\phi).
\]
The pair $(Z_r,U_\star\Omega)$ solves the reduced regulator equations. Their uniqueness follows from physical non-resonance and the stable modes on $\ker M_c$. The reduced optimal input is therefore \eqref{eq:optimal}. Applying \eqref{eq:mismatch} to \eqref{eq:corrected} shows that \eqref{eq:reset} sets its mismatch to zero and keeps it zero. Equation~\eqref{eq:excess} gives the cost claim.

\emph{Independence.} An output-map change has the form $\Theta\mapsto\Theta+D_\Theta U_h^\top$. It leaves $A_r,C_r$ unchanged, while $A_{rh}\mapsto A_{rh}+B_{yr}D_\Theta$, $C_h\mapsto C_h+D_\Theta$ and $R_y\mapsto R_y-D_\Theta R_h$. These terms cancel in \eqref{eq:forcing}. Also $c_i^y\mapsto c_i^y-D_\Theta c_i^h$, so the second equation of \eqref{eq:joint} makes its solution set invariant. For a homogeneous solution $k$, $e^{A_{\zeta}t}k\in\mathcal C$ and
\[
0=\Theta e^{A_{\zeta}t}k=Ce^{(A-LC)t}Mk.
\]
Observability implies $Mk=0$. Conversely, $\mathcal C\cap\ker M$ is $A_{\zeta}$-invariant and satisfies the homogeneous correction equations. These stable directions remain invisible to $K_r$ and $W_r$, and hence to the plant input.
\end{proof}

The correction matrix in \eqref{eq:joint} has rank $nm$. A minimum-norm solution is convenient; other solutions leave different harmless filter transients. For $m=1$, complementary coordinates are absent, but compatibility and internal-model initialization still matter. For $m>1$, fitting only $y-\Theta\zeta$ can miss a complementary transient hidden by the chosen $\Theta$.

\noindent\emph{Connection to Proposition~\ref{prop:compatibility}.} If its additional spectral separation holds, multiplying \eqref{eq:Y} by $M$ gives
\[
(MY-I)A_K=(A-LC)(MY-I),
\]
so $MY=I$. Equation~\eqref{eq:Y} becomes $YA_K=A_\rho Y-B_uK$. Since $M\mathcal C=\R^n$, the quotient by $\mathcal C$ is represented by the invariant space $\ker M$, where $A_\rho=A_\zeta$; its spectrum contains only filter poles. Projecting this last equation onto that quotient and using spectral separation gives $\im Y\subseteq\mathcal C$. Thus
\[
\begin{aligned}
K_oY-K_zW
&=(K_r+K_zW_r)U_c^\top Y-K_zW\\
&=(K+K_zW)MY-K_zW=K.
\end{aligned}
\]
The constructed gains satisfy \eqref{eq:compatibility}; Theorem~\ref{thm:main} does not require this separation or computation of $Y$.

\subsection{Data-based algorithm}
\noindent\emph{Inputs:} order $n$, modal basis, filters, $Q,R$, tuning $\alpha$, exact identification data including filter states, and reset-window samples. \emph{Outputs:} $K_o,K_z$ and the two states in \eqref{eq:reset}.
\begin{enumerate}
\item Verify $\rank\mathcal D=n_r+n+d$; fit the output map $\Theta$.
\item Extract $U_h,U_c$ as above and form \eqref{eq:blocks}.
\item Solve \eqref{eq:reducedcare}--\eqref{eq:tuning} and implement \eqref{eq:controller}.
\item Check reset-window rank $n+d$, fit \eqref{eq:residuals}, and solve \eqref{eq:joint}--\eqref{eq:Psi} using the common local time origin.
\item Apply \eqref{eq:reset}; continue the same dynamics and gains.
\end{enumerate}
The method identifies a nonminimal realization without reconstructing $x$ or a minimal plant model. The identification record can also supply the reset coefficients. A new exogenous amplitude requires a new window and local time origin, with the same gains and no new probing input.

\section{Quadruple-tank example}\label{sec:example}
\subsection{Experimental setting}
We simulate Johansson's minimum-phase quadruple-tank linearization
\cite{Johansson2000}. States are level deviations in cm; inputs are
pump-voltage deviations from 3 V. The nonzero state-matrix entries are
$A_{ii}=-1/T_i$, $A_{13}=1/T_3$, $A_{24}=1/T_4$, where
$(T_1,T_2,T_3,T_4)\simeq(62.70,90.34,23.89,29.99)$ s, and
\[
B\simeq\begin{bmatrix}
0.08325&0\\0&0.06281\\0&0.04786\\0.03122&0
\end{bmatrix},\quad C=[0.5I_2\ 0].
\]
The measured error is $y=Cx-r$, with $r=(0.2,0.1)^\top$ V.
Unmeasured inflows $0.4$ and $0.3\cos(0.02t)$ cm$^3$/s enter tanks 3
and 4 with gains $1/28$ and $1/32$ cm$^{-2}$. We choose
$Q=10I_2$, $R=I_2$, $A_f=\diag(-0.06,-0.08,-0.10,-0.12)$,
$b_f=\mathbf1_4$, $\alpha=0.02$, and
\[
\begin{gathered}
\phi(t)=(1,\cos(0.02t),\sin(0.02t))^\top,
\\[2pt]
\Phi=S_\phi=\begin{bmatrix}0&0&0\\0&0&-0.02\\0&0.02&0\end{bmatrix},\quad
 g=(1,1,0)^\top.
\end{gathered}
\]

For identification, we collect 1500 s of data at 0.5 s intervals using
the PI law $u=-2y+0.02\eta+u_{\rm p}$, $\dot\eta=-y$.
Plant, filter and integral states start at zero. Each input probe sums
five zero-phase sinusoids of amplitude 0.1 V. The frequencies in rad/s are
\[
\begin{aligned}
\omega_1&=(0.007,0.019,0.037,0.061,0.11),\\
\omega_2&=(0.011,0.027,0.047,0.079,0.15).
\end{aligned}
\]
Regression \eqref{eq:data} has rank 19 of 23; synthesis uses 12 of the
16 filter coordinates. A separate run of the designed controller starts
with $z(0)=0$, nonzero filter states of norm $3.164$, and
$x(0)\simeq(-0.1870,-0.1669,0.01122,0.2988)^\top$ cm.
After 20 s of observation without probing, both controller states are
reset; the gains and subsequent dynamics are unchanged.

\subsection{Policy recovery and reset components}
\begin{figure}[t]
\centering
\includegraphics[width=\columnwidth]{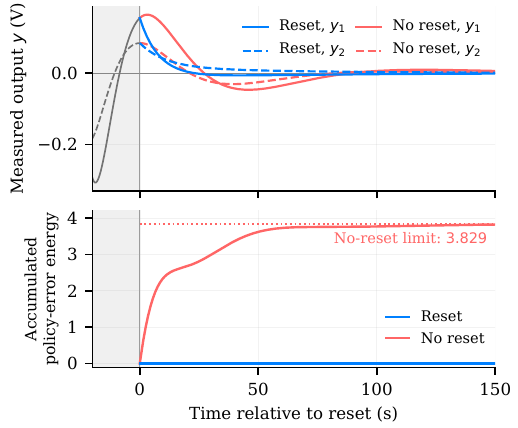}
\caption{With identical gains, the proposed reset recovers the optimal
cost-to-go within the numerical bounds of Table~\ref{tab:ablation}.
Without reset, policy-error energy approaches $3.829$ (dotted).
The shaded observation interval ends at the reset instant.}
\label{fig:tank}
\end{figure}

At $T=20$ s, reset and no-reset branches share the same $x(T),v(T)$.
The optimum is $J_T^\star=3.392$; without reset,
$\Delta J=J_T-J_T^\star=3.829$ and $J_T=7.221$, or $2.13$ times the
optimum. With $e_j(t)=u_j(t)-u_\star(x_j(t),v_j(t))$ evaluated on each
branch, Figure~\ref{fig:tank} shows regulation and accumulated
policy-error energy
\[
E_j(s)=\int_T^{T+s}|e_j(t)|_R^2\,dt.
\]
By \eqref{eq:excess}, $E_j(s)\to\Delta J_j$ as $s\to\infty$.
Matrix exponentials propagate trajectories; quadrature gives $E_j$ and
infinite-horizon Gramians give the costs.

Table~\ref{tab:ablation} isolates the reset components using
\eqref{eq:residuals}--\eqref{eq:joint}. All reset variants include the
prescribed internal-model reset. Residual-only correction keeps only
 the output equations in \eqref{eq:joint}, while fitting both forcing
matrices. It succeeds for the learned output map $\Theta$, but consider
\[
D_\Theta=-(\Theta V_1)(U_h^\top V_1)^\dagger,\quad
\Theta'=\Theta+D_\Theta U_h^\top.
\]
This consistent output map hides the slowest filter mode: the
output-correction rank drops from 8 to 6, while the joint rank stays 8.
The proposed reset therefore succeeds where residual-only correction
fails. The final row retains the full filter correction for $\Theta$
but omits $R_h$ from $E_r,F_r$ and hence $\Psi$, showing why the
persistent forcing must also be preserved.

\begin{table}[t]
\centering
\caption{Reset variants at $T=20\,\mathrm{s}$}
\label{tab:ablation}
\begin{tabular}{lcc}
\toprule
Reset variant & $e_{\max}$ (V) & $\Delta J$\\
\midrule
No reset & $0.687$ & $3.829$\\
Proposed ($\Theta$) & $<2\cdot10^{-9}$ & $<10^{-10}$\\
Residual only ($\Theta$) & $<2\cdot10^{-9}$ & $<10^{-10}$\\
Residual only ($\Theta'$) & $0.253$ & $0.782$\\
Proposed ($\Theta'$) & $<2\cdot10^{-9}$ & $<10^{-10}$\\
Proposed without $R_h$ & $0.0135$ & $0.00115$\\
\bottomrule
\end{tabular}

\smallskip
\begin{minipage}{0.96\columnwidth}\footnotesize
$e_{\max}=\max_{k=0,\ldots,1200}\|e(T+0.5k\,\mathrm{s})\|_2$;
$\Delta J=J_T-J_T^\star$.
\end{minipage}
\end{table}

The proposed inputs for $\Theta,\Theta'$ differ by less than $10^{-9}$ V
on this sampling grid. Five further consistent output maps give Euclidean
input differences below $10^{-9}$ V, sampled every 2 s for 600 s after reset.
The largest tested spectral abscissa of $A_h$ is $+0.317$, while the
implemented closed-loop matrix retains $-0.01689$.

\subsection{Observation-window sensitivity}
For the figure and sensitivity study, a simultaneous fit uses
\[
\begin{aligned}
y(t_k)-\Theta\zeta(t_k)&=\Theta e^{A_\zeta t_k}\delta+R_y\phi(t_k),\\
h(t_k)&=-U_h^\top e^{A_\zeta t_k}\delta+R_h\phi(t_k).
\end{aligned}
\]
The unscaled fit has rank 26 among 34 unknowns; its eight null directions
correspond to non-unique $\delta$. With exact data it implements
\eqref{eq:residuals}--\eqref{eq:joint}, using one local time origin.

At $T=80$ s, 100 trials per window perturb only offline outputs by
independent Gaussian errors of standard deviation $100\,\mu$V
($0.05\%$ of the 0.2 V reference), holding filters and gains fixed.
For 20, 40 and 80 s windows ending at $T$, median excess costs are
$2.86$, $0.00505$ and $6.04\cdot10^{-6}$, versus $0.101$ without reset.
The longer windows retain at least 95\% of the cost improvement in the
median; the 20 s fit is sensitive.
Waiting longer also incurs pre-reset cost.

\balance
\section{Conclusions}
Compatible gains and a joint controller-state reset recover the full-information optimum from exact input-output data. The reset preserves persistent forcing, and the implemented loop is stable independently of the learned output map. Extending the guarantee to noisy data remains open.
\bibliographystyle{IEEEtran}
\bibliography{refs}
\end{document}